\documentclass[11pt,a4paper,reqno]{amsart}
\usepackage[T1]{fontenc}
\usepackage{lmodern}
\usepackage{amssymb,mathtools,microtype}
\usepackage[a4paper,textwidth=158mm,textheight=240mm,centering,
            headheight=14pt,headsep=6mm,footskip=11mm]{geometry}
\usepackage{enumitem}
\usepackage[hidelinks,bookmarksnumbered=true,pdfencoding=auto,
            pdftitle={Bohr embeddings into integer lattices},
            pdfsubject={Topological embeddings of abelian groups with the Bohr topology},
            pdfkeywords={Bohr topology, integer lattices, topological embeddings, syndetic sets},
            pdfauthor={Jiang Yang and Xin Zhang}]{hyperref}
\newcommand{\doi}[1]{\href{https://doi.org/#1}{\nolinkurl{doi:#1}}}
\setlist[enumerate]{leftmargin=2.7em,label=(\roman*),itemsep=2pt,topsep=4pt}
\newtheorem{theorem}{Theorem}[section]
\newtheorem{lemma}[theorem]{Lemma}
\newtheorem{proposition}[theorem]{Proposition}
\newtheorem{corollary}[theorem]{Corollary}
\theoremstyle{definition}
\newtheorem{definition}[theorem]{Definition}
\newtheorem{example}[theorem]{Example}
\theoremstyle{remark}
\newtheorem{remark}[theorem]{Remark}
\numberwithin{equation}{section}
\newcommand{\Z}{\mathbb Z}
\newcommand{\Q}{\mathbb Q}
\newcommand{\R}{\mathbb R}
\newcommand{\T}{\mathbb T}
\newcommand{\bo}[1]{(#1)^\#}
\newcommand{\ee}{\mathrm e}
\newcommand{\ind}{\mathbf 1}
\newcommand{\av}{\mathbb E}
\newcommand{\norm}[1]{\lVert #1\rVert_\infty}
\newcommand{\dist}[1]{\lVert #1\rVert_{\T}}
\newcommand{\lift}[1]{\widetilde{#1}}
\DeclareMathOperator{\Hom}{Hom}
\DeclareMathOperator{\rk}{rk}
\DeclareMathOperator{\supp}{supp}
\newcommand{\Rea}{\operatorname{Re}}

\newcommand{\step}[1]{\par\smallskip\noindent\emph{#1.}\enspace}
\title[Bohr embeddings into integer lattices]{Bohr embeddings into integer lattices}
\author[J. Yang]{Jiang Yang\textsuperscript{*}}
\author[X. Zhang]{Xin Zhang}
\date{}
\thanks{School of Mathematical Sciences, Guangxi Minzu University,
Nanning 530006, P.R. China}
\thanks{\textsuperscript{*}Corresponding author, Jiang Yang
(\href{mailto:yangjiangdy@126.com}{\texttt{yangjiangdy@126.com}}).
Xin Zhang (\href{mailto:15247161004@163.com}{\texttt{15247161004@163.com}})}

\begin{document}
\begin{abstract}
Write $G^\#$ for an abelian group with its Bohr topology.
Every injection from $\bo{\Z^2}$ into $\Z^\#$ is discontinuous at every
point. Thus $\Z^\#$ is not homeomorphic to its square.
Neither $\Q^\#$ nor $\bo{\Q/\Z}$ embeds in $\Z^\#$. This rules out
both homeomorphism and mutual embeddability with $\Z^\#$ in each case.
For every positive integer $s$, the space $G^\#$ embeds in
$\bo{\Z^s}$ precisely when $G$ is
finitely generated of torsion-free rank at most $s$. The same condition
characterizes the existence of a continuous finite-to-one map and,
separately, of a map with uniformly bounded fibers that is continuous at
some point. For countable $G$ and maps fixing zero and continuous
there, we obtain finitely many homomorphisms $G\to\R^s$. At each
point of a syndetic set at least one of them approximates the map
within a fixed bound. The proof combines a fourth-moment estimate
with a measurable four-point equation.
\end{abstract}
\maketitle

\section{Introduction}\label{sec:intro}

How much of the algebraic structure of an abelian group can be recovered
from the topology induced by its characters, once the group law is
forgotten? Let $G^\#$ denote $G$ with this topology. Equivalently, it is
the copy of the discrete group $G$ in its Bohr compactification $bG$,
with the subspace topology \cite{Dik,vD}. A homeomorphism of two such
copies need not respect addition. For a free abelian group of
finite rank, can one recover the rank from the space alone?
The first case asks whether $\Z^\#$ is homeomorphic
to $\Z^\#\times\Z^\#$.

We resolve this case by studying arbitrary maps into an integer lattice.
All embeddings below are topological embeddings, and none of our maps
is required to preserve addition unless explicitly called a homomorphism.
We work in ZFC.

\begin{theorem}\label{thm:square}
Every injection $\bo{\Z^2}\to\Z^\#$ is discontinuous at every point.
In particular, $\Z^\#$ is not homeomorphic to its square.
\end{theorem}

A map is \emph{finite-to-one} if each of its fibers is finite. We say
that it has \emph{uniformly bounded fibers} if one finite constant bounds
the cardinality of every fiber. These conditions have different effects
when continuity is required at just one point.

\begin{theorem}\label{thm:class}
Let $G$ be any abelian group and let $s\ge1$ be an integer.
The following conditions are equivalent.
\begin{enumerate}
\item $G^\#$ embeds in $\bo{\Z^s}$.
\item There exists a continuous finite-to-one map $G^\#\to\bo{\Z^s}$.
\item There exists a map $G^\#\to\bo{\Z^s}$ with uniformly bounded fibers
that is continuous at some point.
\item $G$ is finitely generated and its torsion-free rank is at most $s$.
\end{enumerate}
\end{theorem}

The existence statements in (ii) and (iii) allow different maps.
If one asks only for a finite-to-one map continuous at some point,
finite generation alone is necessary and sufficient
(Corollary~\ref{cor:point}). In particular there is such a map from
$\bo{\Z^2}$ to $\Z^\#$, despite Theorem~\ref{thm:square}.

\subsection*{The homeomorphism questions}
Van Douwen asked in letters to Comfort in 1986 and 1987 whether
cardinality determines the homeomorphism type of $G^\#$
\cite[\S4, Question~4.1]{Dik}. Comfort recorded this as Problem~515
\cite[p.~332, Question~3F.3]{Comfort}. Kunen \cite[Corollary~4.2]{Kunen} separated
countably infinite vector spaces over different prime fields by
ruling out continuous injections between their Bohr spaces.
Dikranjan and Watson \cite[p.~148]{DW} gave an independent negative
answer using groups of large cardinality. On the same page they
explicitly asked whether $\Z^\#$ and $\Q^\#$ are homeomorphic.

In 2001 Comfort, Hern\'andez and Trigos-Arrieta
\cite[\S1, immediately before Question~2]{CHT} asked which spaces in a
list including the Bohr spaces of $\Z$, $\Z^2$, $\Q$ and $\Q/\Z$ are
homeomorphic. One of their results explains why an algebraic comparison
alone can be misleading. Although $\Q$ is torsion-free and
$\Z\times(\Q/\Z)$ contains an infinite torsion subgroup, they proved
\begin{equation}\label{eq:product}
 \Q^\#\ \cong\ \Z^\#\times\bo{\Q/\Z}
 \qquad\text{as topological spaces}
\end{equation}
\cite[Corollary~26(a)]{CHT}. See also \cite[\S5.3]{FHH} for the
interpretation by weakly split extensions. Thus $\bo{\Q/\Z}$ embeds in
the Bohr space of a torsion-free group of rank one
\cite[Example~4.7]{Dik}. We will see why
replacing $\Q$ by $\Z$ as target changes the answer.

Two chapters of \emph{Open Problems in Topology II} distinguish four
specific questions. Two groups are \emph{weakly
Bohr-homeomorphic} if their Bohr spaces embed in each other
\cite[p.~399]{DS}. Dikranjan and Shakhmatov \cite[p.~401]{DS}
refer the ordinary homeomorphism questions for the pairs
$(\Z,\Z^2)$ and $(\Z,\Q)$ to \cite{CHRT,GHW} before asking the
following questions \cite[Question~52]{DS}.
\begin{enumerate}
\item[\textup{952.}] \textup{(i)} Are $\Z$ and $\Q$ weakly Bohr-homeomorphic?
\item[\textup{953.}] \textup{(ii)} Are $\Z$ and $\Q/\Z$ weakly Bohr-homeomorphic?
Are they Bohr-homeomorphic?
\end{enumerate}
The second item spells out both readings of the parenthesis in
Question~52(ii). Galindo, Hern\'andez and Wu
\cite[p.~410, \S3, Question~1]{GHW} ask two ordinary homeomorphism questions.
Their Question~1 carries the joint marginal number 963--964.
In the order printed, the two questions are as follows.
\begin{enumerate}
\item[\textup{963.}] Is $\Z^\#$ homeomorphic to $\bo{\Z^2}$?
\item[\textup{964.}] Is $\Q^\#$ homeomorphic to $\Z^\#$?
\end{enumerate}
In 2009 Comfort posed the square question again in the collection
of Bergelson and Rothschild \cite[pp.~2676--2677, Question~4.1]{BR}.
He pointed out that $\Z$ and $\Z^2$ admit many group topologies
under which the spaces are homeomorphic, including metrizable
topologies induced by countable separating groups of characters.
These comparisons leave open what happens when all characters
are used.

We answer all four questions negatively. The nonexistence of an embedding
$\Q^\#\hookrightarrow\Z^\#$ settles both 952 and 964. For 953 we
exclude an embedding $\bo{\Q/\Z}\hookrightarrow\Z^\#$.

\subsection*{The embedding problem}
For an infinite abelian group, passage to a finite-index subgroup
preserves the Bohr homeomorphism type
\cite[Lemma~3.3.3]{HK}. This gives the implication
\textup{(iv)}$\Rightarrow$\textup{(i)} of Theorem~\ref{thm:class}
in positive rank by passage to the free part. We also give a direct
embedding that also works in rank zero. Our contribution to the
classification is the necessity of \textup{(iv)} under each of the
two map conditions \textup{(ii)} and \textup{(iii)}.

There is a substantial theory for targets of finite exponent. Givens
and Kunen \cite[p.~189]{GK} proved that if $H$ has finite exponent and $G^\#$
embeds in $H^\#$, then $G$ has finite exponent. Here finite exponent
means that a single positive integer annihilates the group. In another
direction, de Leo and Dikranjan \cite[Theorem~1.10]{DL} considered
continuous maps fixing zero from the Bohr space of a countable direct
sum of copies of $\Z/m\Z$, $m>1$, into the Bohr space of a group of
finite exponent. On the sums of $m$ distinct basis elements from a
suitable infinite subsequence, such a map agrees with a homomorphism.
An integer lattice has infinite exponent. The finite list of source
characters supplied by continuity at zero may depend on the target
character. In general no single list suffices, as the identity on
$\Z$ illustrates in Section~\ref{sec:analytic}.

\subsection*{The analytic argument}
The following theorem converts that local information into a global
covering property. We use the maximum norm on $\R^s$. A set $S\subseteq
G$ is syndetic if $D+S=G$ for some finite $D\subseteq G$
\cite[Definition~1]{Sip}.

\begin{theorem}\label{thm:structure}
Let $G$ be a countable abelian group and $s\ge1$ an integer.
Suppose $f:G^\#\to\bo{\Z^s}$ is continuous at $0$ and $f(0)=0$.
There are homomorphisms $A_1,\ldots,A_m:G\to\R^s$, with $1\le m<\infty$,
and a constant $0\le M<\infty$ such that
\begin{equation}\label{eq:strips}
 S=\{g\in G:\min_{1\le i\le m}\norm{f(g)-A_i(g)}\le M\}
 \quad\text{is syndetic}.
\end{equation}
\end{theorem}

We choose the characters witnessing continuity measurably and use
them to build a nonnegative weight. Its Fourier expansion introduces
integrals whose frequencies $f(g)$ depend on the element being
averaged. A convolution estimate removes these frequencies before
averaging. The resulting fourth-moment bound involves a four-point
equation in the compact character group of $G$. If the set of solution triples has positive
measure, we extract an affine representation on a positive-measure
subset of the parameter space, valid simultaneously at all elements
of $G$. We use this representation
to obtain a lower bound uniform over all translates of a finitely
supported probability measure. Negating the support of one such measure
gives the finite cover in \eqref{eq:strips}.

Section~\ref{sec:pre} collects the prerequisites.
Section~\ref{sec:analytic} proves Theorem~\ref{thm:structure},
beginning with the four-point relation and the Fourier estimate. Section~\ref{sec:applications} gives the
classification, the answers to the four questions, and examples
distinguishing the fiber conditions.

\section{Preliminaries}\label{sec:pre}

Groups are abelian and written additively. A countable group may be
finite. Put $\T=\R/\Z$ and $\ee(u)=\exp(2\pi i u)$ for $u\in\R$ or
$u\in\T$. For $u\in\T$ write $\dist{u}$ for the distance of any real
representative of $u$ to $\Z$, with the same notation for real $u$
after reduction modulo one. The norm $\norm{v}$ of a real vector
is the largest absolute value of its coordinates.

\begin{definition}[{\cite{Comfort,DS}}]
\label{def:bohr}
A character of $G$ is a homomorphism $G\to\T$. The \emph{Bohr topology}
on $G$ is the initial topology of all its characters. A neighborhood
base at zero in $G^\#$ consists of the sets
\[
 U(\gamma_1,\ldots,\gamma_r;\epsilon)
 =\{g\in G:\max_{1\le j\le r}\dist{\gamma_j(g)}<\epsilon\},
 \qquad \gamma_j\in\Hom(G,\T),\quad \epsilon>0 .
\]
An embedding is a homeomorphism onto the image with its subspace
topology. Groups $G,H$ are \emph{Bohr-homeomorphic} if $G^\#$ and
$H^\#$ are homeomorphic, and \emph{weakly Bohr-homeomorphic} if
$G^\#$ embeds in $H^\#$ and $H^\#$ embeds in $G^\#$.
\end{definition}

\begin{proposition}[{\cite{DL}}]\label{prop:bohr}
Every group homomorphism is continuous for the Bohr topologies.
If $H\le G$, the inclusion of $H^\#$ into $G^\#$ is a closed
embedding. For abelian groups $G,H$ one has
$\bo{G\times H}=G^\#\times H^\#$.
\end{proposition}

\begin{definition}[{\cite{Sip}}]\label{def:synd}
A subset $S$ of a group $G$ is \emph{syndetic} if $G=D+S$ for a finite
set $D\subseteq G$.
\end{definition}

We denote the torsion-free rank of $G$ by $\rk G$. This is the dimension
of $\Q\otimes_{\Z}G$ over $\Q$, or equivalently the maximum size of a
$\Z$-linearly independent subset of $G$.

\begin{theorem}[{\cite[Theorem~3]{DF}}]\label{thm:fg}
Every finitely generated abelian group of torsion-free rank $r$ is
isomorphic to $\Z^r\times F$ for a finite abelian group $F$. The group
$F$ is a finite direct product of cyclic groups.
\end{theorem}

We write $|E|$ for Lebesgue measure in Euclidean space and for normalized
Haar measure on a torus, including products of tori. In counting arguments $|D|$ denotes cardinality. Subsets of the
parameter tori are always measured by Haar measure. The indicator of $E$ is $\ind_E$.
All the analytic facts below are stated in the forms used here.

\begin{theorem}[{\cite[Theorem~3.21]{FReal}}]\label{thm:density}
For a measurable set $\Omega\subseteq\R^d$, at almost every $u\in\Omega$
the proportion of $\Omega$ in the axis-parallel cube centered at $u$
tends to one as its side length tends to zero.
\end{theorem}

\begin{proposition}[{\cite[Proposition~2.42, Theorem~4.6(b) and Corollary~4.34]{FHar}}]
\label{prop:torus}
For $u\in L^1(\T^d)$ one has
$\|u(\,\cdot+h)-u\|_1\to0$ as $h\to0$.
If $u,v\in L^1(\T)$ satisfy
$\int_\T u(t)\ee(-nt)\,dt=\int_\T v(t)\ee(-nt)\,dt$ for all $n\in\Z$,
then $u=v$ almost everywhere.
\end{proposition}

\begin{theorem}[{\cite[Theorem~8.22(f)]{FReal}}]\label{thm:RL}
If $u\in L^1(\R^d)$, then
$\int_{\R^d}u(v)\ee(v\cdot\lambda)\,dv\to0$ as
$\norm{\lambda}\to\infty$ in $\R^d$.
\end{theorem}

\section{The uniform structure theorem}\label{sec:analytic}

Throughout this section, $G$ is countable and $s$ is a
positive integer. Set
\[
 P=\T^s,\qquad K=\Hom(G,\T)\subseteq\T^G .
\]
The character equations define a closed subgroup of $\T^G$. Thus
$K$, with the topology of pointwise convergence, is compact and
metrizable. We use the Borel representative $\lift t\in[0,1)^s$ of a
point $t\in P$. For a homomorphism $A:G\to\R^s$ define a continuous
homomorphism $L_A:\R^s\to K$ by
\[
 L_A(v)(g)=v\cdot A(g)\pmod 1 .
\]
We call $\xi:P\to K$ \emph{affine on} $B\subseteq P$ if there exist
$b\in K$ and such an $A$ for which
\begin{equation}\label{eq:affine}
 \xi(t)=b+L_A(\lift t)\qquad(t\in B).
\end{equation}
The use of representatives permits arbitrary real coefficients in
$A(g)$. We require one representation on all of $B$.

\subsection*{Extracting an affine restriction}
For a Borel set $E\subseteq P$ put
\[
 Q_E=\{(x,y,z)\in P^3:x,y,z,x+y-z\in E\}.
\]
Given a Borel map $\xi:P\to K$, write
\[
 \Delta\xi(x,y,z)=\xi(x)+\xi(y)-\xi(z)-\xi(x+y-z).
\]
The identity $\Delta\xi=0$ says that $\xi$ preserves the additive
relation $x+y=z+(x+y-z)$ at this quadruple. We call this the
Freiman four-point relation for $\xi$.

\begin{lemma}\label{lem:aff}
If $|Q_E\cap\{\Delta\xi=0_K\}|>0$, then $\xi$ is affine on a Borel
subset of $E$ of positive measure.
\end{lemma}

The comparison of two translates in the proof is related to
stability arguments for the measurable Pexider equation, as in
Christ \cite[Lemma~16]{Christ} (Lemma~7.2 in the preprint).
There one controls a complex-valued equation outside a small exceptional
set. Here we start with a compact-group identity on a set of arbitrarily
small positive measure. We first construct
increments in $K$ itself. This ensures that all coordinates will use
the same subset of $E$.

\begin{proof}
\emph{Common increments.}
By Fubini's theorem fix $z$ such that the set $\Omega$ of pairs
$(x,y)$ with $(x,y,z)\in Q_E$ and $\Delta\xi(x,y,z)=0_K$ has
positive measure. Identify it with its representatives in $[0,1)^{2s}$.
The boundary of this domain is null. At a density point of $\Omega$
in its interior, Theorem~\ref{thm:density} gives a cube $I\times J$
with $I,J$ of equal side length and with closures in
$(0,1)^s$, such that
\[
 |(I\times J)\setminus\Omega|<0.01|I||J|.
\]
Choose an open cube $U$ centered at zero in $\R^s$ so small that
$I+h,J+h\subset(0,1)^s$ and
\[
 |I\cap(I-h)|>0.99|I|,\qquad |J\cap(J-h)|>0.99|J|
 \qquad(h\in U).
\]
This is possible since the overlap in each coordinate tends to the
full side length as $h\to0$.

Fix $h\in U$. For $(x,y)\in I\times J$ the pair $(x+h,y)$ leaves
the rectangle on a set of relative measure less than $0.01$. The
portion staying in the rectangle but missing $\Omega$ also has
relative measure less than $0.01$, by translation invariance.
The same estimates apply to $(x,y+h)$. Hence both pairs belong to
$\Omega$ on a set of relative measure greater than $0.96$. Their
sums are equal in $P$. Subtracting the two identities gives
\[
 x,x+h,y,y+h\in E,\qquad
 \xi(x+h)-\xi(x)=\xi(y+h)-\xi(y).
\]
By Fubini, some $y$ has a section of good pairs of measure greater
than $0.96|I|$. Put $a(h)=\xi(y+h)-\xi(y)$ in $K$. Then
\begin{equation}\label{eq:Dh}
 D_h=\{x\in I:x,x+h\in E,\ \xi(x+h)-\xi(x)=a(h)\},
 \qquad |D_h|>0.96|I|.
\end{equation}
Two different values would give disjoint subsets of $I$, each of
measure greater than $|I|/2$. Thus $a(h)$ is unique.
The choice of $y$ may depend on $h$.

\step{Local additivity and continuity}
For $h,k,h+k\in U$, remove from $I\cap(I-h)$ the exceptional sets
for $D_h$, $D_{h+k}$ and $D_k-h$. By \eqref{eq:Dh},
\[
 |D_h\cap D_{h+k}\cap(D_k-h)|
 \ge (0.99-3\cdot0.04)|I|>0 .
\]
At a point of this intersection, the increments from $x$ to $x+h$
and from $x+h$ to $x+h+k$ add to the increment from $x$ to $x+h+k$.
Consequently $a(h+k)=a(h)+a(k)$ for every such pair $h,k$.

For $g\in G$ put $u_g(x)=\ee(\xi(x)(g))$. On $D_h$ the modulus of
$u_g(x+h)-u_g(x)$ is $|\ee(a(h)(g))-1|$. By
Proposition~\ref{prop:torus},
\[
 0.96|I|\,|\ee(a(h)(g))-1|
 \le\int_P |u_g(x+h)-u_g(x)|\,dx\longrightarrow0 .
\]
Since $a(0)=0_K$, this gives continuity at zero in the pointwise
topology of $K$. Local additivity now gives continuity throughout $U$.
No measurability of a choice $y=y(h)$ was needed.

\step{Lifting the coordinates}
Fix $g\in G$. On a smaller open cube $U_g$ centered at zero,
$a(h)(g)$ has a continuous real representative
$\lambda_g(h)\in(-1/8,1/8)$. For $h,k,h+k\in U_g$ the additive defect
of $\lambda_g$ is an integer of absolute value less than $3/8$.
It is therefore zero. Take $t_0>0$ with $[-t_0,t_0]^s\subset U_g$.
Writing $e_j$ for the $j$th coordinate vector, division into equal
steps and change of sign give
\[
 \lambda_g(rt_0e_j)=r\lambda_g(t_0e_j)
 \qquad(r\in\Q,\ |r|\le1).
\]
Continuity extends this to all real $r\in[-1,1]$. Adding one coordinate
at a time inside the cube gives $\lambda_g(h)=h\cdot A(g)$ there,
where $A(g)_j=\lambda_g(t_0e_j)/t_0$.

For any $h\in U$, choose $n$ so large that $h/n\in[-t_0,t_0]^s$.
Since every intermediate point $jh/n$, $0\le j\le n$, lies in $U$,
addition in $\T$ gives
\begin{equation}\label{eq:lift}
 a(h)(g)=n a(h/n)(g)=h\cdot A(g)\pmod1 .
\end{equation}
Thus \eqref{eq:lift} holds on the original $U$ for every $g$, even
though the initial lifting radius and $n$ can depend on $g$.
For any $g,g'\in G$, the fact that $a(h)$ is a character implies
\[
 h\cdot\big(A(g+g')-A(g)-A(g')\big)\in\Z\qquad(h\in U).
\]
A real linear form taking integer values on a neighborhood of zero
vanishes identically. Hence $A$ is a homomorphism and $a(h)=L_A(h)$
on $U$.

\step{A single set of positive measure}
The map $(x,h)\mapsto\xi(x+h)-\xi(x)-a(h)$ into $K$ is Borel by
continuity of $a$ and the Borel measurability of $\xi$.
Intersecting its zero set in $I\times U$ with the conditions
$x,x+h\in E$ gives the Borel set $\{(x,h):x\in D_h\}$.
Its measure is at least
$0.96|I||U|$. Fubini's theorem gives $x_0\in I$ for which
$H=\{h\in U:x_0\in D_h\}$ has positive measure. The translate
$B=x_0+H$ is a Borel subset of $E$ of positive measure. There is no
change of representatives across the boundary of the fundamental
domain, so for $t=x_0+h\in B$ we have
\[
 \xi(t)=\xi(x_0)+L_A(h)
       =\xi(x_0)-L_A(\lift x_0)+L_A(\lift t).
\]
This is \eqref{eq:affine} in $K$ at every point of $B$.
\end{proof}

\begin{remark}\label{rem:coordinates}
A separate positive-measure assertion for each finite list of
coordinates would not suffice in Lemma~\ref{lem:aff}. For example,
let $G=\bigoplus_{j\ge1}\Z/2\Z$ and identify $K$ with
$\{0,1/2\}^{\mathbb N}$. Send $t\in[0,1)$ to its sequence of binary
digits divided by two, using the terminating expansion at dyadic
rationals. This Borel injection is constant on a dyadic interval
after evaluation at any prescribed finite family of elements of $G$.
Those evaluations satisfy the four-point relation on a set of triples
of positive measure, by taking $x,y,z$ sufficiently close to the center
of the interval. Yet every homomorphism $G\to\R$ is zero, so an affine
restriction of the full map would have to be constant. Even in
\eqref{eq:lift}, there need not be a common neighborhood of zero on which all
coordinates have representatives in $(-1/8,1/8)$. Indeed, for
$a(h)(m)=mh\bmod 1$ on $G=\Z$ take $h=1/(2m)$ with $m$ arbitrarily
large.
\end{remark}

\subsection*{Character averages}
For a finitely supported probability measure $\mu$ on $G$ we write
$\av_{\mu}u=\sum_{g\in G}\mu(g)u(g)$. We use sequences of such measures
with the property
\begin{equation}\label{eq:test}
 h_N(\gamma):=\av_{\mu_N}\ee(\gamma(g))
 \longrightarrow\ind_{\{0_K\}}(\gamma)\qquad(\gamma\in K).
\end{equation}
To construct one, enumerate $G$ as $g_1,g_2,\ldots$, allowing
repetitions. Let $\mu_N$ be the distribution of $\sum_{j=1}^N n_jg_j$,
where the $n_j$ are independent and uniform on $\{0,\ldots,N-1\}$.
For fixed $\gamma\ne0_K$ choose $j$ with $\gamma(g_j)\ne0$. For
$N\ge j$ all factors of the resulting product of averages have
modulus at most one, and the $j$th gives
\[
 |h_N(\gamma)|\le
 \left|\frac1N\sum_{n=0}^{N-1}\ee(n\gamma(g_j))\right|
 \le\frac{2}{N|1-\ee(\gamma(g_j))|}.
\]
This proves \eqref{eq:test}, including for groups with torsion,
since $h_N(0_K)=1$.

Write $\tau_a\mu$ for the image of $\mu$ under $g\mapsto a+g$.
For any sequence satisfying \eqref{eq:test} put
\[
 \rho_N(\gamma)=|h_N(\gamma)-\ind_{\{0_K\}}(\gamma)|.
\]
For every $a\in G$ and $\gamma\in K$ we have
\begin{equation}\label{eq:rho}
 \left|\av_{\tau_a\mu_N}\ee(\gamma(g))-\ind_{\{0_K\}}(\gamma)\right|
 =\rho_N(\gamma)\le1 ,
\end{equation}
because translation multiplies $h_N(\gamma)$ by $\ee(\gamma(a))$.
The error is uniform in the translate but convergence need
only be pointwise in $\gamma$. Indeed, the uniform measures on
$\{0,\ldots,N-1\}\subset\Z$ satisfy \eqref{eq:test}, but the averages
at the nonzero characters $n\mapsto n/N^2\bmod1$ ($N\ge2$) tend to one.

\subsection*{A variable frequency}
The next estimate allows the frequency to depend arbitrarily on the
group element. In the first part the error bound is independent of
that dependence.

\begin{lemma}\label{lem:fourier}
Let $E\subseteq P$ and $\xi:P\to K$ be Borel, let $F:G\to\Z^s$ be any
map, and define
\[
 I(g)=\int_E \ee\big(\lift t\cdot F(g)-\xi(t)(g)\big)\,dt .
\]
For any sequence as in \eqref{eq:test} the following assertions hold.
\begin{enumerate}
\item If $\xi$ is affine on no Borel subset of $E$ of positive measure,
then for every $a\in G$,
\begin{equation}\label{eq:fourth}
 \av_{\tau_a\mu_N}|I|^4
 \le R_N(\xi,E):=\int_{Q_E}\rho_N(-\Delta\xi(x,y,z))\,dx\,dy\,dz
 \longrightarrow0 .
\end{equation}
\item If $\xi(t)=b+L_A(\lift t)$ on $E$, then for each $\eta>0$ there
is $M<\infty$ such that for every $g\in G$,
\begin{equation}\label{eq:decay}
 \norm{F(g)-A(g)}>M\quad\Longrightarrow\quad |I(g)|<\eta .
\end{equation}
\end{enumerate}
\end{lemma}

\begin{proof}
Fix $g$ and set $u_g(t)=\ind_E(t)\ee(-\xi(t)(g))$ and
$\chi_g(t)=\ee(\lift t\cdot F(g))$. Since $F(g)$ has integer coordinates,
$\chi_g$ is a character of $P$ in multiplicative notation. In particular,
$\chi_g(x)\chi_g(y)=\chi_g(x+y)$ even when taking representatives
introduces a carry. With
$(u*u)(v)=\int_P u(x)u(v-x)\,dx$, Fubini's theorem and the substitution
$v=x+y$ give
\[
 I(g)^2=\int_P (u_g*u_g)(v)\chi_g(v)\,dv,\qquad
 |I(g)|^4\le\|u_g*u_g\|_2^2
\]
by Cauchy--Schwarz and $\|\chi_g\|_2=1$. Expanding the last norm and
putting $y=v-x$ yields
\begin{align}
 \|u_g*u_g\|_2^2
 &=\int_{P^3} u_g(x)u_g(v-x)
       \overline{u_g(z)u_g(v-z)}\,dx\,dz\,dv \notag\\
 &=\int_{Q_E}\ee\big(-\Delta\xi(x,y,z)(g)\big)\,dx\,dy\,dz .
 \label{eq:collision}
\end{align}
The integrands above are bounded and Borel, so the changes in the
order of integration are valid. The frequency $F(g)$ has disappeared. For each fixed triple, the
character in \eqref{eq:collision} is independent of $N$. Averaging
\eqref{eq:collision} and using \eqref{eq:rho} inside the integral gives
\[
 \sup_{a\in G}\left|
 \av_{\tau_a\mu_N}\|u_g*u_g\|_2^2
 -\big|Q_E\cap\{\Delta\xi=0_K\}\big|
 \right|\le R_N(\xi,E).
\]
Since $0\le \rho_N\le1$ and $\rho_N$ tends pointwise to zero,
dominated convergence gives $R_N(\xi,E)\to0$. In case (i) the
four-point relation has measure zero in $Q_E$ by Lemma~\ref{lem:aff},
proving \eqref{eq:fourth}.

In case (ii) let $\lift E$ be the representatives of $E$ in $[0,1)^s$,
a Borel set obtained by restricting the inverse image under the
quotient map. Then
\[
 I(g)=\ee(-b(g))\int_{\R^s}\ind_{\lift E}(v)
         \ee\big(v\cdot(F(g)-A(g))\big)\,dv .
\]
Theorem~\ref{thm:RL} applied to this fixed integrable function gives
\eqref{eq:decay} for all the real frequencies $F(g)-A(g)$ at once.
\end{proof}

It is the average of the convolution bound in \eqref{eq:collision}
that converges to the measure of the four-point relation. For example,
if $E=P$, $\xi=0$ and $F$ is a fixed nonzero integer vector, the
relation holds everywhere and $I$ vanishes identically.

\subsection*{Measurable choice of the source characters}

We now prove Theorem~\ref{thm:structure}. Fix $f:G^\#\to\bo{\Z^s}$
continuous at $0$ with $f(0)=0$. We first choose neighborhoods in the
source as functions of the target character. We then average over the
parameter set, keeping the estimates valid when the set is restricted.

\begin{lemma}\label{lem:selection}
There exist integers $r\ge1$, $q\ge3$, a compact set $E_0\subseteq P$
of positive measure and Borel maps $\gamma_1,\ldots,\gamma_r:P\to K$
such that for every $t\in E_0$ and every $g\in G$,
\begin{equation}\label{eq:witness}
 \max_{1\le j\le r}\dist{\gamma_j(t)(g)}<1/q
 \quad\Longrightarrow\quad \dist{\lift t\cdot f(g)}\le1/8 .
\end{equation}
\end{lemma}

\begin{proof}
For each $t\in P$, the map $g\mapsto\lift t\cdot f(g)\bmod1$ is
continuous at zero. By Definition~\ref{def:bohr}, shrinking the radius
and adjoining the zero character if necessary gives a tuple satisfying
\eqref{eq:witness} for this $t$ and some $r,q$.

Fix $r,q$ and let $C_{r,q}\subseteq P\times K^r$ consist of the pairs
$(t,\gamma)$ for which the implication holds for all $g$, with the
entries of the tuple $\gamma$ in place of $\gamma_j(t)$. For fixed $g$
a violation is open. Indeed, the two inequalities specifying a violation
are strict, and $t\mapsto\lift t\cdot f(g)\bmod1$ is continuous by
integrality of $f(g)$. Hence $C_{r,q}$ is compact. Its projection to $P$
is compact as well. The countably many projections cover $P$, so there
is a pair $r,q$ whose projection $E_0$ has positive measure.

Equip $K^r$ with a compatible metric. Starting with $K^r$, cover each
compact set at level $n-1$ by finitely many nonempty compact subsets
of diameter at most $2^{-n}$, in a fixed order. For each $t\in E_0$
choose at level $n$ the first child of the previously chosen set that
meets the fiber $C_{r,q}(t)$. For a fixed compact set $H$ the test
$H\cap C_{r,q}(t)\ne\varnothing$ is closed in $t$, by projection of
$C_{r,q}\cap(P\times H)$. Thus each finite-level choice is Borel.
The intersections of the chosen sets with the fiber are nested
nonempty compact sets of diameters tending to zero. Their common
point is unique. Representatives fixed in advance in the individual
sets give finite-valued Borel functions converging to this point.
The coordinates of their limit, extended by zero off $E_0$, have
the required properties.
\end{proof}

The numbers $r,q$ are fixed on $E_0$, while the characters may vary.
Even for $f(n)=n$ on $\Z$, a fixed tuple cannot work on a Borel parameter
set $B$ of positive measure. Even if the radius varies, the closed
sets of parameters for which the tuple works with radius $1/q$
cover $B$, so we may restrict $B$ to a positive-measure subset with $q$ fixed.
The corresponding basic neighborhood contains integers
$n$ of arbitrarily large modulus, by the finite cover
argument of Lemma~\ref{lem:open} below.
Equation~\eqref{eq:witness} would imply
$\Rea\int_B\ee(nt)\,dt\ge |B|\cos(\pi/4)$ for all these $n$,
contrary to Theorem~\ref{thm:RL} on representatives of $B$.

\subsection*{A uniform bound over all translates}
\begin{proof}[Proof of Theorem~\ref{thm:structure}]
Take the data of Lemma~\ref{lem:selection}. Fix a sequence satisfying
\eqref{eq:test} and put $\delta=1/q$, $\kappa=\cos(\pi/4)$.

\step{A nonnegative weight}
Let
\[
 p(u)=(\delta-\dist{u})_+,\qquad
 W(g,t)=\prod_{j=1}^r p(\gamma_j(t)(g)).
\]
On $\T$, $p$ is the convolution of the indicator of the arc
$[-\delta/2,\delta/2]$ with itself. Indeed, the overlap of the two arcs
has length $(\delta-\dist{u})_+$ since $\delta\le1/3$. Its Fourier
coefficients are
\[
 \widehat p(0)=\delta^2,\qquad
 \widehat p(n)=\left(\frac{\sin(\pi n\delta)}{\pi n}\right)^2
 \quad(n\ne0).
\]
They are even, nonnegative and summable. The Fourier series converges
absolutely and uniformly to a continuous function, which is $p$ by
Proposition~\ref{prop:torus} and continuity. For $k\in\Z^r$ set
$\xi_k(t)=\sum_j k_j\gamma_j(t)$ and $c_k=\prod_j\widehat p(k_j)$.
Multiplying the series and evaluating at zero gives
\begin{equation}\label{eq:weight}
 W(g,t)=\sum_{k\in\Z^r} c_k\ee(-\xi_k(t)(g)),\qquad
 c_k\ge0,\quad c_0=\delta^{2r},\quad \sum_k c_k=\delta^r .
\end{equation}

\step{A lower bound on every Borel restriction}
When $W(g,t)>0$, the strict premise in \eqref{eq:witness} holds.
Thus for all $t\in E_0$ and $g\in G$, including the points where
$W$ vanishes,
\[
 \Rea\big(\ee(\lift t\cdot f(g))W(g,t)\big)\ge\kappa W(g,t).
\]
For a Borel set $E\subseteq E_0$ put
\[
 J_E(g)=\int_E \ee(\lift t\cdot f(g))W(g,t)\,dt,\qquad
 T_N(E)=\sum_k c_k\int_E \rho_N(-\xi_k(t))\,dt .
\]
For each fixed $E$ we have $T_N(E)\to0$ by dominated convergence
with respect to Haar measure and the finite measure giving mass $c_k$
to $k$. For every $a\in G$ write $\nu_{N,a}=\tau_a\mu_N$. Apply
\eqref{eq:rho} to the expansion of $W$ after taking the preceding
real-part bound. This gives
\begin{align}
 \Rea\av_{\nu_{N,a}}J_E
 &\ge\kappa\sum_k c_k|\{t\in E:\xi_k(t)=0_K\}|-\kappa T_N(E)
 \notag\\
 &\ge\kappa c_0|E|-\kappa T_N(E).
 \label{eq:lower}
\end{align}
In particular the main term scales with the measure of the restricted
set. The estimate holds for every translate with the same error.

\step{A finite choice of affine restrictions}
Choose a finite $\Lambda\subset\Z^r$ containing zero with
\[
 \sum_{k\notin\Lambda}c_k<\kappa c_0/4 .
\]
Starting with $E_0$, consider the indices of $\Lambda$ one at a time.
If the current set $E'$ contains a Borel set $B$ with $|B|>0$ on which
$\xi_k$ is affine, replace $E'$ by $B$, record the corresponding
$b_k,A_k$ and put $k$ in $\Lambda_1$. Otherwise keep $E'$ and put
$k$ in $\Lambda_2$. The chosen affine identity persists under further
restriction. So does the nonexistence of a positive-measure affine
restriction. There are only finitely many steps, hence the final
Borel set $E$ has positive measure. We have $0\in\Lambda_1$, with
$A_0=0$. No countable intersection of positive-measure sets is involved.

\step{An upper bound off the approximating set}
With this fixed $E$, let $I_k$ denote the integral in
Lemma~\ref{lem:fourier} for $F=f$ and $\xi=\xi_k$. Put
$\alpha=\kappa c_0|E|>0$ and $C_\Lambda=\sum_{k\in\Lambda}c_k$.
By part (ii) of that lemma, taking the maximum of finitely many
thresholds gives one $M\ge0$ such that for every $k\in\Lambda_1$
and $g\in G$,
\[
 \norm{f(g)-A_k(g)}>M
 \quad\Longrightarrow\quad |I_k(g)|<\frac{\alpha}{4C_\Lambda}.
\]
Define $S$ by \eqref{eq:strips} using the family $(A_k)_{k\in\Lambda_1}$
and this $M$. The series in \eqref{eq:weight} gives $J_E=\sum_k c_k I_k$
by absolute convergence. Off $S$ the affine terms have total modulus
at most $\alpha/4$. Since $|I_k|\le|E|$, the tail contributes at most
$\alpha/4$ as well. Hence
\begin{equation}\label{eq:outside}
 |J_E(g)|\le \alpha/2+\sum_{k\in\Lambda_2}c_k|I_k(g)|
 \qquad(g\notin S).
\end{equation}

\step{One finite set of translates}
For $k\in\Lambda_2$ put $R_{N,k}=R_N(\xi_k,E)$.
By H\"older's inequality and \eqref{eq:fourth},
$\av_{\nu_{N,a}}|I_k|\le R_{N,k}^{1/4}$ for every $a$.
On $S$ use $|J_E|\le\delta^r|E|$. Combining \eqref{eq:lower}
and \eqref{eq:outside} gives, simultaneously for all $a\in G$,
\begin{equation}\label{eq:uniform}
 \alpha-\kappa T_N(E)
 \le\Rea\av_{\nu_{N,a}}J_E
 \le\frac{\alpha}{2}+\delta^r|E|\nu_{N,a}(S)
          +\sum_{k\in\Lambda_2} c_k R_{N,k}^{1/4}.
\end{equation}
Here the contribution of the constant on $G\setminus S$ was bounded by
$\alpha/2$ using $\nu_{N,a}(G\setminus S)\le1$. Put
\[
 \varepsilon_N=\kappa T_N(E)+
       \sum_{k\in\Lambda_2}c_k R_{N,k}^{1/4}.
\]
All the sets and homomorphisms have already been fixed.
The error $\varepsilon_N$ tends to zero and contains no $a$.
For each $N$, \eqref{eq:uniform} therefore gives
\[
 \delta^r|E|\inf_{a\in G}(\tau_a\mu_N)(S)
 \ge \alpha/2-\varepsilon_N.
\]
Taking the lower limit and using $c_0=\delta^{2r}$ yields
\begin{equation}\label{eq:positive}
 \liminf_{N\to\infty}\ \inf_{a\in G}(\tau_a\mu_N)(S)
 \ \ge\ \frac{\alpha}{2\delta^r|E|}
 =\frac{\kappa\delta^r}{2}>0 .
\end{equation}
Fix one $N$ for which $\varepsilon_N<\alpha/4$. For every $a\in G$,
the measure $(\tau_a\mu_N)(S)$ is positive, so there is a
$b\in\supp\mu_N$ with $a+b\in S$. Thus $D=-\supp\mu_N$ is finite
and $D+S=G$, as claimed.
\end{proof}

The infimum over translates in \eqref{eq:positive} is essential to
this last deduction. On $\Z$ the uniform measures on
$\{0,\ldots,N-1\}$ give mass one to the nonnegative integers, a set
whose finitely many translates always have a common lower bound.

\section{Classification and applications}\label{sec:applications}

For any map $f:G^\#\to\bo{\Z^s}$ continuous at $a$, the map
\begin{equation}\label{eq:normal}
 g\longmapsto f(a+g)-f(a)
\end{equation}
is continuous at zero and takes zero to zero. Translations are
homeomorphisms, so this normalization preserves injectivity, the
cardinalities of the fibers up to reindexing, and global continuity
when present.

\subsection*{The integers and their square}
We first give the counting argument in dimension two. It illustrates
why a finite family in Theorem~\ref{thm:structure} is sufficient.

\begin{proof}[Proof of Theorem~\ref{thm:square}]
Suppose an injection $f:\bo{\Z^2}\to\Z^\#$ has a point of continuity.
Normalize by \eqref{eq:normal} and use the same letter $f$ for the
resulting map. Take $S,M,A_i$ as in Theorem~\ref{thm:structure} and a
finite $D$ with $D+S=\Z^2$. Write
\[
 A_i(m,n)=u_i m+v_i n,\quad C=\max_i(|u_i|+|v_i|),\quad
 L=\max_{d\in D}\norm d .
\]
Put $B_n=[-n,n]^2\cap\Z^2$ for integers $n\ge0$. Fix an integer $N>L$.
If $x\in B_{N-L}$ and $x=d+y$ with $d\in D$ and $y\in S$, then
$\norm y\le N$. Thus $B_{N-L}\subseteq D+(B_N\cap S)$. On $B_N\cap S$ every value of $f$
belongs to $[-CN-M,CN+M]\cap\Z$, regardless of the choice of $i$.
As the values are distinct, we obtain
\[
 \frac{(2(N-L)+1)^2}{|D|}\le |B_N\cap S|
 \le 2\lfloor CN+M\rfloor+1.
\]
This is impossible for large integers $N$. The product assertion
follows from Proposition~\ref{prop:bohr}.
\end{proof}

\subsection*{Two finiteness lemmas}
We will use the following elementary connection between finite
generation and real vector homomorphisms.

\begin{lemma}\label{lem:proper}
Let $B:G\to\R^d$ be a homomorphism such that $B^{-1}(C)$ is finite
for every bounded $C\subseteq\R^d$. Then $G$ is finitely generated
and $\rk G\le d$.
\end{lemma}

\begin{proof}
Choose $x_1,\ldots,x_\ell\in G$ whose images form a real basis of the
real span of $B(G)$. They are $\Z$-linearly independent in $G$.
For any $x\in G$ write $B(x)=\sum_j t_jB(x_j)$. Then
\[
 x-\sum_j\lfloor t_j\rfloor x_j\ \in\
 B^{-1}\left(\left\{\sum_j u_jB(x_j):0\le u_j<1\right\}\right).
\]
The right-hand side is finite. Thus the free subgroup generated by
the $x_j$ has finite index in $G$. Adjoining finitely many coset
representatives gives a finite generating set. A positive integer
annihilates the finite quotient, so every element of $G$ has a positive
multiple in this free subgroup. It follows that $\rk G=\ell\le d$.
If $\ell=0$ the argument simply says that $G=B^{-1}(\{0\})$ is finite.
\end{proof}

\begin{lemma}\label{lem:open}
Every nonempty open subset of $G^\#$ is syndetic.
\end{lemma}

\begin{proof}
Let $V$ be such a set. Choose $v+U\subseteq V$, where
$U=U(\gamma_1,\ldots,\gamma_r;\epsilon)$ is as in
Definition~\ref{def:bohr}. Map $G$ into $\T^r$ by the tuple of
characters. Partition the torus into finitely many sets of diameter
less than $\epsilon$ for the maximum of the circle distances.
For every part meeting the image take one representative $b$ in
$G$ whose image lies in that part. Each $x\in G$ has a representative
$b$ with $x-b\in U$. Thus $x=(b-v)+(v+x-b)$ belongs to $(b-v)+V$,
giving the required finite cover.
\end{proof}

\subsection*{The classification}
The two map conditions in Theorem~\ref{thm:class} lead to different
ways of bounding the rank. Under one-point continuity we use growth
of finite boxes. Under global continuity we show that a single
homomorphism suffices on a nonempty open set.

\begin{proof}[Proof of Theorem~\ref{thm:class}]
An embedding is a continuous injection, so (i) implies (ii) and
(iii). Either of the latter conditions makes $G$ a countable union
of finite fibers, since $\Z^s$ is countable. Thus $G$ is countable
and we can apply Theorem~\ref{thm:structure} after normalizing the
map by \eqref{eq:normal}. Write $f$ for the normalized map and put
\[
 S_i=\{x\in G:\norm{f(x)-A_i(x)}\le M\},\qquad
 S=\bigcup_{i=1}^m S_i,\qquad G=D+S
\]
with $D$ finite.

\step{Finite generation from finite fibers}
For both (ii) and (iii) put
$B=(A_1,\ldots,A_m):G\to\R^{sm}$ and
$C_D=\max_{1\le i\le m,\,d\in D}\norm{A_i(d)}$.
If $\norm{B(x)}\le R$, write $x=d+y$ with $d\in D$ and $y\in S_i$
for some $i$. Then
\begin{equation}\label{eq:bounded}
 \norm{f(y)}
 \le M+\norm{A_i(x)-A_i(d)}
 \le M+R+C_D .
\end{equation}
The right-hand side is fixed for the given $R$. Only finitely many
integer vectors satisfy this bound. Since each fiber of $f$ is finite,
only finitely many $y$ and hence finitely many $x$ are possible.
Lemma~\ref{lem:proper} gives finite generation. At this stage the
rank bound is only $sm$.

\step{The rank bound under (iii)}
Take a uniform fiber bound $K_0$. If $\rk G>s$, choose independent
elements $z_1,\ldots,z_{s+1}$ of $G$ and let
$C=\sum_{j=1}^{s+1}\norm{B(z_j)}$. For each positive integer $N$, the elements
$x=\sum_{j=1}^{s+1}n_jz_j$ with $n_j\in\Z$, $|n_j|\le N$, are distinct and
satisfy $\norm{B(x)}\le CN$. By \eqref{eq:bounded} there are at most
$(2\lfloor CN+M+C_D\rfloor+1)^s$ possible values of $f(y)$.
Each allows at most $K_0$ choices of $y$, and each $y$ at most $|D|$
choices of $x$. Consequently
\[
 (2N+1)^{s+1}\le
 |D|K_0(2\lfloor CN+M+C_D\rfloor+1)^s,
\]
a contradiction for large $N$. This proves (iv) under (iii).

\step{The rank bound under (ii)}
Here $f$ is continuous everywhere. Endow $\R^s$ with the topology
induced by the maps $v\mapsto t\cdot v\bmod1$ for $t\in\R^s$.
This topology is coarser than the Euclidean topology and is Hausdorff.
Indeed, for $w\ne0$, the choice $t=w/(2\|w\|_2^2)$ separates $w$
from zero. The Euclidean compact cube $[-M,M]^s$ is therefore compact
and closed in the induced topology.

For every $t$, the composition of $f$ with the character of $\Z^s$
of frequency $t$ is continuous, and $x\mapsto t\cdot A_i(x)\bmod1$
is itself a character of $G$. Thus $f-A_i$ is continuous into the
specified topology on $\R^s$, and each $S_i$ is closed in $G^\#$.
The finitely many closed sets $d+S_i$ cover $G$. If all had empty
interior, the intersection of their dense open complements would be
dense and empty. Hence some $S_i$ contains a nonempty open set $V$.
By Lemma~\ref{lem:open}, $G=D'+V$ for a finite set $D'$.

Keep this single $i$ fixed. If $\norm{A_i(x)}\le R$, write
$x=d'+y$ with $d'\in D'$ and $y\in V$. Then
\[
 \norm{f(y)}\le M+R+\max_{d'\in D'}\norm{A_i(d')}.
\]
Finite fibers again give only finitely many $x$.
Lemma~\ref{lem:proper} applied to $A_i:G\to\R^s$ gives (iv) with
the required rank bound.

\step{From (iv) to (i)}
By Theorem~\ref{thm:fg} and Proposition~\ref{prop:bohr} we may take
$G=\Z^r\times F$ with $0\le r\le s$ and $F$ finite.
For $r>0$ the finite-index result of Hart and Kunen
\cite[Lemma~3.3.3]{HK} already gives $G^\#\cong\bo{\Z^r}$.
For an explicit embedding in all cases, let $\iota:\Z^r\to\Z^s$
be the coordinate inclusion, take an integer $q>|F|$ and choose
an injection $j:F\to\{0,\ldots,q-1\}$. Define
\begin{equation}\label{eq:embed}
 \Phi(n,a)=q\iota(n)+j(a)e_1 .
\end{equation}
A finite abelian group has the discrete Bohr topology, since its
cyclic factors have characters separating points. Reduction of the
first target coordinate modulo $q$ is continuous into a finite
discrete group. It separates the slices indexed by $a$, making each
relatively open and closed in the image. On each slice \eqref{eq:embed}
is an injective homomorphism followed by a translation. It has a
continuous inverse on its image by Proposition~\ref{prop:bohr}.
Explicitly, after removing the translation, a source character with
real frequency representative $u\in\R^r$ is recovered by the target
frequency $(u/q,0_{s-r})\in\R^s$, with an empty last block if $r=s$. Pasting on the slices gives the embedding.
This includes $r=0$, when each slice is a singleton, and $r=s$, when
no extra coordinate is available.
\end{proof}

\begin{remark}\label{rem:boundary}
The finite-generation step does not presuppose a decomposition of $G$.
For instance, an infinite torsion subgroup, even one of unbounded
exponent, lies in the kernel of every homomorphism $B:G\to\R^{sm}$, contradicting
the finiteness of $B^{-1}(\{0\})$. For a nonzero non-finitely generated
subgroup of $\Q$, rescale to have $1\in G$. Reduced denominators are
unbounded, since otherwise $G$ would lie in a cyclic subgroup of $\Q$.
For every reduced $p/q\in G$, B\'ezout's identity gives $1/q\in G$.
Infinitely many distinct such elements have bounded images
$B(1/q)=B(1)/q$. Lemma~\ref{lem:proper} also covers mixed groups
without a splitting assumption. For uncountable $G$ even a set map
to $\Z^s$ with finite fibers is impossible.
\end{remark}

\subsection*{Consequences for the four questions}
\begin{corollary}\label{cor:pairs}
For positive integers $d,s$, the space $\bo{\Z^d}$ embeds in
$\bo{\Z^s}$ if and only if $d\le s$. They are homeomorphic if and
only if $d=s$. Neither $\Q^\#$ nor $\bo{\Q/\Z}$ admits a continuous
finite-to-one map into $\bo{\Z^s}$.
\end{corollary}

\begin{proof}
The first assertion follows from Theorem~\ref{thm:class}, and a
homeomorphism gives embeddings both ways. If $d=s$ the identity
suffices. Each finite subset of $\Q$ lies in $(1/q)\Z$ for a common
denominator $q$, and each finite subset of $\Q/\Z$ generates a finite
subgroup. Neither group is finitely generated, so the last assertion
follows from the same theorem.
\end{proof}

For \emph{963}, Proposition~\ref{prop:bohr} identifies the square with
$\bo{\Z^2}$. The coordinate axis gives one embedding, while
Theorem~\ref{thm:square} excludes even an injection in the reverse
direction continuous at a single point. For \emph{964}, a homeomorphism would give a
continuous injection of $\Q^\#$ into $\Z^\#$, excluded by
Corollary~\ref{cor:pairs}. For \emph{952}, the natural inclusion
$\Z^\#\hookrightarrow\Q^\#$ is an embedding by
Proposition~\ref{prop:bohr}, but the same corollary excludes
the embedding needed in the opposite direction. Finally, for
\emph{953}, the failure of $\bo{\Q/\Z}\hookrightarrow\Z^\#$ rules out
both mutual embeddability and homeomorphism. No assertion about an
embedding $\Z^\#\hookrightarrow\bo{\Q/\Z}$ is needed. The answers are
related also by \eqref{eq:product}, since an embedding
$\Q^\#\hookrightarrow\Z^\#$ would restrict on a product slice to an
embedding of $\bo{\Q/\Z}$ into $\Z^\#$.

\subsection*{The distinction between the two fiber conditions}
\begin{corollary}\label{cor:point}
Let $G$ be an abelian group and $s\ge1$ an integer. A finite-to-one
map $G^\#\to\bo{\Z^s}$ continuous at some point exists if and only if
$G$ is finitely generated.
\end{corollary}

\begin{proof}
For necessity normalize at a point of continuity. Countability and
the finite-generation argument through \eqref{eq:bounded} require
only finite fibers in addition to continuity at the chosen point.
Conversely, let $G=\Z^r\times F$ with $F$ finite. If $r=0$ use the
zero map. Otherwise, for each $(n,a)$ choose the least $j$ satisfying
$|n_j|=\norm n$ and set $f(n,a)=n_j e_1$. The fiber over $ke_1$ is
contained in $([-|k|,|k|]^r\cap\Z^r)\times F$ and all other fibers
are empty. For a neighborhood $V$ of zero in $\bo{\Z^s}$, take a
neighborhood $U$ of zero in $\Z^\#$ with $Ue_1\subseteq V$.
Then $U^r\times F$ is a neighborhood of zero mapped into $V$.
\end{proof}

\begin{example}\label{ex:sharp}
For $G=\Z^2$ and $s=1$ the construction gives
\[
 f(m,n)=
 \begin{cases}
 m &\text{if } |m|\ge |n|,\\
 n &\text{if } |m|< |n|.
 \end{cases}
\]
The zero fiber is a singleton. For $k\ne0$ the two cases contribute
$2|k|+1$ and $2|k|-1$ points, respectively, so $|f^{-1}(k)|=4|k|$.
The points of continuity are exactly the diagonal. Indeed,
$f(U\times U)\subseteq U$ for any $U\subseteq\Z$. If $a\ne b$, fix
an integer $p>|a-b|$. In any basic rectangle about $(a,b)$ keep the
selected coordinate fixed and vary the other within its original
residue class modulo $p$. This is a nonempty open restriction in
$\Z^\#$ and hence unbounded by Lemma~\ref{lem:open}. Choose the varying
coordinate to have larger modulus than the fixed one.
The value of $f$ then leaves the residue class of $f(a,b)$ modulo $p$,
which is an open neighborhood of $f(a,b)$.

This same map needs more than one homomorphism in
Theorem~\ref{thm:structure}. Both coordinate projections together
work with $M=0$. Given a single homomorphism $A:\Z^2\to\R$, choose a
coordinate projection $\pi\ne A$ and an integer vector $v$ for which
the chosen coordinate strictly dominates in absolute value and
$(\pi-A)(v)\ne0$. Such a vector exists by taking a rational point
of the open cone off the kernel of the nonzero real linear extension
of $\pi-A$, and clearing denominators. For any nonempty finite
$D\subset\Z^2$, all $Nv-d$ with $d\in D$ lie in that cone for large
$N$. Therefore
\[
 \min_{d\in D}|f(Nv-d)-A(Nv-d)|
 \ge N|(\pi-A)(v)|-\max_{d\in D}|(\pi-A)(d)|\longrightarrow\infty .
\]
No fixed bound $M$ can give the required cover with this $A$.
\end{example}

Continuity at one point does not ensure that the sets $S_i$ in the
proof of Theorem~\ref{thm:class} are closed. For example, the permutation of $\Z$
interchanging $1$ and $2$ and fixing every other integer agrees with
the identity on a neighborhood of zero. For $A(n)=n$ and $M=0$ the
corresponding set is $\Z\setminus\{1,2\}$, which is not closed in
$\Z^\#$ by Lemma~\ref{lem:open}.

\section*{Declaration of AI use}
AI tools were used to assist the research exploration, manuscript
preparation, and refinement of the manuscript's structure. The authors
take full responsibility for the mathematical results and the content
of this article.

\clearpage
\providecommand{\bysame}{\leavevmode\hbox to3em{\hrulefill}\thinspace}
\providecommand{\MR}{\relax\ifhmode\unskip\space\fi MR }
\providecommand{\MRhref}[2]{%
  \href{http://www.ams.org/mathscinet-getitem?mr=#1}{#2}
}
\providecommand{\href}[2]{#2}

\end{document}